\documentclass[11pt]{article}

\usepackage{amssymb}
\usepackage{graphics}

\newcommand{\qed}{$\;\;\;\Box$}
\newenvironment{proof}{\par\smallbreak{\sl Proof.~}}
{\unskip\nobreak\hfill \qed \par\medbreak}

\newcounter{claim}
\renewcommand{\theclaim}{\arabic{claim}}
{\par\medskip\par}

\newcounter{cclaim}
\renewcommand{\thecclaim}{\arabic{cclaim}}
{\par\medskip\par}

{$\Box$\par\smallbreak}

\newcommand{\hide}[1]{}

\newcommand{\N}{{\mathbb N}}

\newcommand{\R}{{\mathbb R}}

\newcommand{\LL}{{\cal L}}

\newcommand{\beq}{\begin{equation}}
\newcommand{\ee}{\end{equation}}

\renewcommand{\d}{\partial}

\newtheorem{thm}{Theorem}[section]
\newtheorem{lemma}[thm]{Lemma}

\newtheorem{rem}[thm]{Remark}

\newcommand{\al}{\alpha}

\newcommand{\vp}{\varphi}

\newcommand{\reff}[1]{(\ref{#1})}     

\newcommand{\dd}{\!\;\mathrm{d}}

\title{
Higher Regularity of Bounded Solutions to Nonautonomous  Semilinear Wave Equations} 

\newcounter{thesame}
\author{
	Irina Kmit
	\thanks{Institute of Mathematics, Humboldt University of Berlin. On leave from the
		Institute for Applied Problems of Mechanics and Mathematics,
		Ukrainian National Academy of Sciences. {\small   E-mail:
			{\tt irina.kmit@hu-berlin.de}}}
	\ \ \ Lutz Recke \thanks{Institute of Mathematics, Humboldt University of Berlin.
		{\small   E-mail:
			{\tt lutz.recke@hu-berlin.de}}
}}

\date{}

\begin{document}

\maketitle

\begin{abstract}
 We consider one-dimensional nonautonomous semilinear wave equations with Dirichlet boundary conditions, where $a(t,x)$ is the wave-speed coefficient and $f(t,x,u,\d_tu,\d_xu)$ is the nonlinearity. If   $\inf_{t,x}a(t,x)>0$  and the data are sufficiently smooth and bounded, then a bounded classical solution $u_*$ is $C^{n+2}$-smooth, provided it satisfies, for each $m=1,\ldots,n$, a nonresonance condition that generally depends on both $m$ and $u_*$. 
If $f(t,x,u,v,w)=f_0(t,x,u)+f_1(t,x)v+f_2(t,x)w$, these conditions are independent of $u_*$. If $a$ is time-independent, they are independent of $m$. 
If  $a(t,x)=a_0(x)$ and
$f(t,x,u,v,w)=f_0(t,x,u)+f_1(x)v+f_2(x)w$,  then all nonresonance conditions 
are independent of both $u_*$ and $m$ and are equivalent to the single condition
$
\int_0^1\frac{f_1(x)}{a_0(x)}\dd x \not=0.
$ 
If the nonresonance condition corresponding to $m=1$ is not satisfied, a bounded classical solution need not be of class $C^3$, even if all data are arbitrarily smooth and bounded.

The proof uses integration along characteristics to transform the problem into a system of functional partial integral equations for the time derivatives of $\partial_tu_*-a\partial_xu_*$ and $\partial_tu_*+a\partial_xu_*$. An abstract smoothing lemma shows that this system becomes increasingly smoothing as further nonresonance conditions are satisfied.	

\end{abstract}



\section{Introduction}\label{sec:intr}
This paper concerns  bounded classical solutions to 1D nonautonomous semilinear  wave equations of the type 
\beq\label{eq:1.1}
\d_t^2u(t,x)- a(t,x)\d_x\big(a(t,x)\d_xu(t,x)\big)=f(t,x,u(t,x),\d_tu(t,x),\d_xu(t,x))
\ee
for $t \in \R$ and $x \in [0,1]$, with 
Dirichlet boundary conditions
\beq\label{eq:1.2}
u(t,0) = u_0(t),\; u(t,1)=u_1(t), \quad t \in \R.
\ee
We suppose that 
\beq\label{acond}
\inf\{a(t,x):t\in \R,\; x \in [0,1]\}>0.
\ee
Moreover, we suppose that
there exists $n \in \N$ such that
\begin{eqnarray}
	\label{n}
	&&a \in C^{n+1}(\R\times [0,1]), \;f \in C^{n+1}(\R\times [0,1]\times \R^3), \;u_0,u_1 \in C^{n+2}(\R),\\
	\label{asmooth}
	&&\sup\{|\d_t^l\d_x^ma(t,x)|\,:\; t \in \R,\; x \in [0,1],\:  0\le l+m\le n+1\}<\infty,\\
	\label{bsmooth}
	&&\sup\left\{\left|\frac{d^m}{dt^m}u_0(t)\right|+\left|\frac{d^m}{dt^m}u_1(t)\right|\,:\; t \in \R,\; 0 \le m \le n+2\right\}<\infty
\end{eqnarray}
and that for any $R>0$
\begin{eqnarray}\label{fsmooth}
	\sup\Big\{|\d_t^i\d_x^j\d_u^k\d_v^l\d_w^mf(t,x,u,v,w)|:
	t \in \R,x \in [0,1],u,v,w \in [-R,R],\nonumber\\
	0\le i+j+k+l+m\le n+1\Big\}<\infty.
\end{eqnarray}

The characteristics $\tau_j \in C^{n+2}([0,1]\times \R \times [0,1])$, $j=1,2$,  corresponding to equation \reff{eq:1.1}, are the solutions to the initial value problems
\beq\label{char}
\partial_\xi\tau_j(\xi,t,x)=\frac{(-1)^j}{a(\tau_j(\xi,t,x),\xi)},\quad
\tau_j(x,t,x)=t,
\ee
and, because of assumptions 
\reff{acond}--\reff{asmooth}, they are well-defined for all $\xi,x \in [0,1]$ and $t \in \R$.

As usual, the space of bounded continuous functions on $\R \times [0,1]$ is denoted by
$BC(\R \times [0,1])$,
and for $m \in \N$ we denote
\begin{eqnarray*}
	BC^m(\R \times [0,1]):=\Big\{u \in C^m(\R \times [0,1]): \; \d_t^k\d_x^lu \in BC(\R \times [0,1]) \\
	\mbox{ for all } 0 \le k+l \le m\Big\}.
\end{eqnarray*}
The function spaces $BC(\R)$, $BC^m(\R)$, $BC([0,1]\times \R\times [0,1])$,
and   $BC^m([0,1]\times \R\times [0,1])$ are defined similarly.

For $j=1,2$ and 
$u \in BC^2(\R \times [0,1])$, we define functions $\phi^u_j:\R \times [0,1]\to \R$,  
$\vp^u_j:\R\to \R$, and
$\al_j:\R\to \R$
by
\begin{eqnarray}
	\phi^u_1(t,x)&:=&\displaystyle-\frac{\d_vf(t,x,u(t,x),\d_tu(t,x),\d_xu(t,x))}{a(t,x)}\nonumber\\ 
	&&\displaystyle-\frac{\d_wf(t,x,u(t,x),\d_tu(t,x),\d_xu(t,x))}{a(t,x)^2},
	\label{F1def}\\ 
	\phi^u_2(t,x)&:=&\displaystyle-\frac{\d_vf(t,x,u(t,x),\d_tu(t,x),\d_xu(t,x))}{a(t,x)}\nonumber\\ 
	&&\displaystyle+\frac{\d_wf(t,x,u(t,x),\d_tu(t,x),\d_xu(t,x))}{a(t,x)^2},\label{F2def}\\
	\vp^u_1(t)
	&:=&\displaystyle\int_0^1\Big(\phi^u_1(\tau_1(\xi,t,1),\xi)+\phi^u_2(\tau_2(\xi,\tau_1(0,t,1),0),\xi)
	\Big)\dd\xi,\label{p1def}\\ 
	\label{p2def}
	\vp^u_2(t)
	&:=&\displaystyle\int_0^1\Big(\phi^u_1(\tau_1(\xi,\tau_2(1,t,0),1),\xi)+\phi^u_2(\tau_2(\xi,t,0),\xi)
	\Big)\dd\xi,\\ 
	\label{all1def}
	\al_1(t)&:=&\displaystyle\int_0^1\left(\frac{\d_ta(\tau_1(\xi,t,1),\xi)}{a(\tau_1(\xi,t,1),\xi)^2}+\frac{\d_ta(\tau_2(\xi,\tau_1(0,t,1),0),\xi)}{a(\tau_2(\xi,\tau_1(0,t,1),0),\xi)^2}\right)\dd\xi,\\ 
	\label{all2def}
	\al_2(t)&:=&\displaystyle\int_0^1\left(\frac{\d_ta(\tau_1(\xi,\tau_2(1,t,0),1),\xi)}{a(\tau_1(\xi,\tau_2(1,t,0),1),\xi)^2}+
	\frac{\d_ta(\tau_2(\xi,t,0),\xi)}{a(\tau_2(\xi,t,0),\xi)^2}\right)\dd\xi.
\end{eqnarray}
In \reff{F1def} and \reff{F2def}, we denote by  $\d_vf$ and $\d_wf$  the partial derivarives of the function~$f$ with respect to its fourth and fifth variables, which are called $v$ and $w$, respectively.

Using this notation, we formulate 
our main result as follows:
\begin{thm}\label{main}
	Suppose \reff{acond}--\reff{fsmooth} hold, and let $u_* \in BC^2(\R \times [0,1])$ be a solution to \reff{eq:1.1},\reff{eq:1.2} such that, for each $m=1,\ldots,n$, 
	\beq
	\label{rescond1}
	\inf_{t \in \R}\left|\vp_j^{u_*}(t)-
	\left(m+\frac{1}{2}\right)\al_j(t)\right|>0\quad
	\mbox{ for } j=1 \mbox{ or for } j=2.
	\ee
	Then $u_* \in BC^{n+2}(\R \times [0,1])$.
\end{thm}

Our  paper is organized as follows: 

In Subsection~\ref{sec:remarks} we present some remarks, mainly about special cases of Theorem \ref{main} (time-periodic problems, linear and partially linear problems, autonomous and close to autonomous problems), about the concrete forms of the nonresonance conditions \reff{rescond1} in those special cases, about existence and local uniqueness of solutions to 
\reff{eq:1.1},\reff{eq:1.2},
about counterexamples to higher-order smoothness or
local uniqueness of solutions to 
\reff{eq:1.1},\reff{eq:1.2}, and about modifications 
of Theorem \ref{main} for other boundary conditions and more space dimensions.

Subsection~\ref{sec:related} reviews related work and highlights the novelty of our results.

In Section~\ref{sec:FOS} we transform the hyperbolic second-order equation \reff{eq:1.1} with boundary conditions \reff{eq:1.2} for the function $u_*$ into the hyperbolic first-order system \reff{FOS} with boundary conditions \reff{bc} for the functions $\d_tu_*+a\d_xu_*$ and 
$\d_tu_*-a\d_xu_* $.

In Section~\ref{sec:Inteq} we integrate the hyperbolic first-order system \reff{FOS} along its characteristics 
and, this way, we transform system \reff{FOS} 
into the system \reff{sys1},\reff{sys2} of functional partial integral equations for the functions $\d_t(\d_tu_*+a\d_xu_*)$ and $\d_t(\d_tu_*-a\d_xu_*)$.

In Section~\ref{Fredholmness of the linearization1} we show that system \reff{sys1},\reff{sys2} is smoothing if 
the system \reff{sysbc3},\reff{sysbc4} 
of linear functional equations for
the functions $[\d_t(\d_tu_*+a\d_xu_*)]_{x=1}$ and $[\d_t(\d_tu_*-a\d_xu_*)]_{x=0}$, is smoothing.
Here we use the boundary conditions.

And finally, Section~\ref{App} (Appendix) presents a lemma about sufficient conditions for systems of linear functional equations to be smoothing. This is where the nonresonance conditions \reff{rescond1} come into  play.

\subsection{Some remarks}\label{sec:remarks}

\begin{rem}\rm
	In the quasilinear case, wave equations of the form  \reff{eq:1.1} are also called variational wave equations,  cf. e.g. \cite{Bressan}. Of course, the results of Theorem \ref{main} can easily be extended to wave equations of the form
	$$
	\d^2_tu(t,x)-a(t,x)^2\d^2_xu(t,x)=g(t,x,u(t,x),\d_tu(t,x),\d_xu(t,x))
	$$
	by replacing the right-hand side $f$ in \reff{eq:1.1} with
	$
	f(t,x,u,v,w)=g(t,x,u,v,w)+a(t,x)\d_xa(t,x)w.
	$
	In this case, the dependence of the nonresonance conditions on the functions $a$, $g$ and $u_*$ is slightly more complicated than in \reff{rescond1}.
\end{rem}

\begin{rem}\rm
	If the functions $a,f$ and $u_*$ are T-periodic with respect to $t$, then   condition  \reff{rescond1} is satisfied if and only if for $j=1$ or for $j=2$ we have
	\beq
	\label{per}
	\vp_j^{u_*}(t)-\left(m+\frac{1}{2}\right)\al_j(t)\not=0\quad
	\mbox{ for all } t \in [0,T].
	\ee
	Indeed, in this case,
	$\tau_j(\xi,t+T,x)=\tau_j(\xi,t,x)+T$.
	Hence, \reff{F1def}--\reff{all2def} yield that the left-hand side of \reff{per}
	is $T$-periodic with respect to $t$.
\end{rem}

\begin{rem}\rm
	If  the function $f$ is of the form $f(t,x,u,v,w)=f_0(t,x,u)+f_1(t,x)v+f_2(t,x)w$, then the functions $\phi_1^u$ and $\phi_2^u$ do not depend on $u$, and, hence,
	the condition \reff{rescond1}  does not depend on $u_*$.
	In this particular case and with 
	time-periodic functions $a,f_0,f_1,f_2,u_0,u_1$, and $u_*$, Theorem \ref{main} was already proved in \cite{KRsecond}.
\end{rem}

\begin{rem}
	\label{HaleSch}
	\rm
	If the function $a$ does not depend on $t$, i.e. $a(t,x)=a_0(x)$, then 
	$\al_1(t)=\al_2(t)=0$, and, hence
	the condition \reff{rescond1}  does not depend on $m$ and is reduced to 
	\beq
	\label{aut}
	\inf_{t \in \R}|\vp_j^{u_*}(t)|>0\quad
	\mbox{ for } j=1 \mbox{ or for } j=2.
	\ee
	If, moreover, the function $f$ is of the form $f(t,x,u,v,w)=f_0(t,x,u)+f_1(x)v+f_2(x)w$, then
	$$
	\phi^u_j(t,x)=-\frac{f_1(x)}{a_0(x)}+(-1)^j\frac{f_2(x)}{a_0(x)^2}
	\quad\mbox{ and }\quad
	\vp_1^u(t)=\vp_2^u(t)=
	-2\int_0^1\frac{f_1(x)}{a_0(x)}\dd x. 
	$$
	Therefore, 
	in this case the condition \reff{rescond1} does not depend neither on $m$ nor on $u_*$, and it is satisfied if and only if
	$$
	\int_0^1\frac{f_1(x)}{a_0(x)}\dd x \not=0.
	$$
	This is the setting of  J.~K.~Hale and J.~Scheuerle~\cite{HaleScheuerle}, where 
	problem \reff{eq:1.1},\reff{eq:1.2}
	with $a(t,x)=1$,
	$f(t,x,u,v,w)=f_0(x,u)+\delta v$, $u_0(x)=u_1(x)=0$, and small $\delta>0$
	was studied for bounded solutions $u_*$ that are  close to being time-independent.
	Here the nonresonance conditions are satisfied because of
	$
	\vp_1^u(t)=\vp_2^u(t)=-2\delta\not=0.
	$
	The authors used an abstract result stating, roughly speaking, that solutions to certain autonomous evolution equations
	that remain close to a steady state for all times are as smooth with respect to time as the data of the equations.

	In \cite{KR_autonom}, we considered 
	\reff{eq:1.1},\reff{eq:1.2}
	with $a(t,x)=a_0(x)$, 
	$f(t,x,u,v,w)=f_0(x,u,v,w)$, and $u_0(x)=u_1(x)=0$,
	studying time-periodic solutions $u_*$ that may be far from stationary. There we used an abstract result of E. N. Dancer \cite {Dancer} about regularity of solutions to equivariant equations and applied it to the problem of regularity of periodic solutions to abstract autonomous evolution equations. The main assumption in  \cite{KR_autonom} is
	the time-periodic version of the nonresonance condition \reff{aut}, which is
	\beq
	\label{aut1}
	\vp_1^{u_*}(t)\not=0 \ \mbox{ for all } t 
	\quad\mbox{ or }\quad
	\vp_2^{u_*}(t)\not=0\ \mbox{ for all } t. 
	\ee 
\end{rem}

\begin{rem}\rm
	\label{counter}
	If $a(t,x)=a_0(x)$ and $f(t,x,u,v,w)=f_0(t,x,u)$, then for all $m$  condition \reff{rescond1} 
	is violated, and bounded classical solutions to \reff{eq:1.1},\reff{eq:1.2}
	lack higher order regularity, in general, even if all data are arbitrarily smooth and bounded, as the following example shows:
	Take a 2-periodic function $\bar u \in C^2(\R)\setminus C^3(\R)$, and set
	\beq
	\label{ex}
	u(t,x):=\bar u(t+x)-\bar u(t-x)\quad \mbox{ for } t \in \R,\; x \in [0,1].
	\ee
	Then $u$ is a bounded classical solution to \reff{eq:1.1},\reff{eq:1.2} with $a(t,x)=1$, $f(t,x,u,v,w)= 0$, and  $u_0(t)=u_1(t)=0$, but $u$ is not $C^3$-smooth.
\end{rem}

\begin{rem}
	\label{lnRemark}
	\rm
	If  $a(t,x)=a_0(t)$ and 
	$f(t,x,u,v,w)=f_0(t,x,u)$, then, again,
	for all~$m$  the condition \reff{rescond1}, which is in this case
	$$
	\inf_{t \in \R}\left|\al_j(t)\right|>0
	\quad\mbox{ for } j=1 \mbox{ or for } j=2,
	$$
	is violated.
	Indeed, because of \reff{char} we have in this case that
	$$
	\int_0^1\frac{a_0'(\tau_j(\xi,t,x))}{a_0(\tau_j(\xi,t,x))^2}\dd\xi=
	(-1)^j\int_0^1\frac{d}{d\xi}\ln a_0(\tau_j(\xi,t,x))\dd\xi=
	(-1)^j\ln \frac{a_0(\tau_j(1,t,x))}{a_0(\tau_j(0,t,x))}
	$$
	and, hence, 
	\begin{eqnarray}\al_1(t)&=&\int_0^1\left(\frac{a'_0(\tau_1(\xi,t,1))}{a_0(\tau_1(\xi,t,1))^2}
		+\frac{a'_0(\tau_2(\xi,\tau_1(0,t,1),0))}{a_0(\tau_2(\xi,\tau_1(0,t,1),0))
			^2}\right)\dd\xi\nonumber\\
		&=&-\ln \frac{a_0(t)}{a_0(\tau_1(0,t,1))}+\ln \frac{a_0(\tau_2(1,\tau_1(0,t,1)))}{a_0(\tau_1(0,t,1))}
		=\ln \frac{a_0(\tau_2(1,\tau_1(0,t,1),0))}{a_0(t)}.
		\label{al1def}
	\end{eqnarray}
	Similarly,
	\beq
	\label{al2def}
	\al_2(t)=\ln\frac{a_0(\tau_1(0,\tau_2(1,t,0),1))}{a_0(t)}.
	\ee
	Suppose, for example, that $\inf_{t \in \R}\al_1(t)>0$. Then \reff{al1def} yields that there exists $c>1$ with $c a_0(t)\le a_0(\tau_2(0,\tau_1(0,t,1),1))$ for all $t \in \R$.
	Denote $\tau(t):=\tau_2(0,\tau_1(0,t,1),1)$. Thus, for all $t \in \R$, we have
	$$
	a_0(t) \le \frac{a_0(\tau(t))}{c}\le \frac{a_0(\tau(\tau(t)))}{c^2}\le
	\frac{a_0(\tau(\tau(\tau(t))))}{c^3}\ldots,
	$$
	which contradicts  the boundedness of  $a_0$
	and  assumption \reff{acond}.
	
	Similarly one shows that it is impossible that $\sup_{t \in \R}\al_1(t)<0$, or that $\inf_{t \in \R}\al_2(t)>0$, or that $\sup_{t \in \R}\al_2(t)<0$.
\end{rem}

\begin{rem}\rm
	An example more interesting than \reff{ex} of a bounded classical solution to \reff{eq:1.1},\reff{eq:1.2} that is not $C^3$-smooth is given as follows. Take $\al \in C^4(\R)$ such that $\al' \in BC^3(\R)$ and $\inf_{t\in\R}\al'(t) > 0$, choose a $2$-periodic function $\bar u \in C^2(\R)\setminus C^3(\R)$, and set
	$$
	u(t,x):=\bar u(\al(t)+x)-\bar u(\al(t)-x) \quad \mbox{for } t \in \R,\; x \in [0,1].
	$$
	Then $u$ is a bounded classical solution to \reff{eq:1.1},\reff{eq:1.2} (not in $C^3$) with
	$$
	a(t,x)=\al'(t),\quad f(t,x,u,v,w)=\frac{\al''(t)}{\al'(t)}v,\quad u_0(t)=u_1(t)=0.
	$$
	In this case,
	$$
	\Phi_j(t,x)-\left(m+\frac{1}{2}\right)\frac{\d_t a(t,x)}{a(t,x)^2}
	= -\left(m+\frac{3}{2}\right)\frac{\d_t a(t,x)}{a(t,x)^2},
	$$
	and hence condition \reff{rescond1} is not satisfied (cf. Remark~\ref{lnRemark}).	
\end{rem}

\begin{rem}\rm
	Suppose  that $a(t,x)=a_0(t)$. 
	Since
	$\tau_1(0,\tau_2(1,t,0),1)>t$ and $\tau_2(1,\tau_1(0,t,1),0)>t$
	for all $t\in\R$, we obtain the following:
	If $a_0$ attains a strict global maximum at $t=t_{\max}$
	and a strict global minimum at $t=t_{\min}$,
	then, by \reff{al1def} and \reff{al2def},
	$\al_j(t_{\max})<0<\al_j(t_{\min})$ for $j=1,2.$
	Consequently, the nonresonance condition \reff{rescond1}
	cannot be satisfied for sufficiently large $m$.
	
\end{rem}

\begin{rem}\rm
	If the problem \reff{eq:1.1},\reff{eq:1.2} is sufficiently close to be autonomous, and if its solution $u_*$ is sufficiently close to a time-independent function, then, roughly speaking, the following is true:
	If
	$
	a(t,x) \approx a_0(x), \ f(t,x,u,v,w)\approx f_0(x,u,v,w), \
	u_0(t)\approx 0, \ u_1(t)\approx 0$, and $u_*(t,x)\approx u_{**}(x),
	$
	then   condition \reff{rescond1} is satisfied if
	$$
	\int_0^1\frac{\d_vf_0(x,u_{**}(x),0,u'_{**}(x))}{a_0(x)}\dd x \not=0.
	$$
\end{rem}

\begin{rem}\rm
	The present paper addresses  neither the existence, nor the local uniqueness, nor the continuous dependence on the data of bounded classical solutions to~\reff{eq:1.1},~\reff{eq:1.2}.
	
	In \cite{KR_IFT}, we established a result of implicit function theorem type 
	for time-periodic solutions to problems of the form \reff{eq:1.1},\reff{eq:1.2}, with $a(t,x)=a_0(x)$ and periodic functions $f(\cdot,x,u,v,w)$. This result concerns the
	existence and local uniqueness of solutions $u \approx u_*$, their regularity with respect to $t$ and $x$, and their smooth dependence on control parameters.
	The nonresonance conditions \reff{aut1}
	are key assumptions on the ``starting solution'' $u_*$.
	The counterexample in Remark \ref{counter}  shows that, in general,  local uniqueness of bounded classical solutions to \reff{eq:1.1},\reff{eq:1.2} may fail if  \reff{aut1} is not satisfied.
\end{rem}

\begin{rem}\rm
	It is easy to verify that Theorem \ref{main} remains essentially unchanged if the two Dirichlet boundary conditions \reff{eq:1.2} are replaced by one Dirichlet and one Robin boundary condition, or by two Robin boundary conditions, or by periodic boundary conditions, or even by appropriate nonlinear or nonlocal boundary conditions. 
	In the proof of Theorem \ref{main} the 
	boundary conditions \reff{eq:1.2} are used only at one place:
	They imply that the system \reff{sysb1},\reff{sysb2} and the system \reff{sysbc1},\reff{sysbc2} are equivalent.
\end{rem}
\begin{rem}\rm
	Unfortunately, we do not know how to generalize Theorem \ref{main} to the case of more than one space dimension. In the present paper we essentially use the method of integration along characteristics, which is limited to the case of one space dimension, in general.
	
	For linear autonomous hyperbolic PDEs it is well-known that the case of one space dimension essentially differes from that of more than one space dimension: In the one-dimensional case the corresponding differential operators satisfy the spectral mapping property in $L^p$-spaces (\cite{Lopes}) and $C$-spaces (\cite{Lichtner}), and they generate Riesz bases (\cite{Guo,Luo}). This is not true, in general, if the space dimension is larger than one (see the counterexample of M. Renardy in \cite{Renardy}).
\end{rem}

\subsection{Related work}\label{sec:related}
Besides \cite{HaleScheuerle} 
(cf. Remark \ref{HaleSch}) we do not now results about regularity of general bounded solutions to semilinear wave equations.
In  \cite{HaleScheuerle} 
the authors considered autonomous equations of the form $\d_t^2u-\d_x^2u=\delta \d_tu+f(x,u)$ with homogeneous Dirichlet boundary conditions, and the nonresonance condition \reff{rescond1} is atomatically satisfied due to their assumption on $\delta>0$.

In \cite{Alonso}, the authors prove the existence of
bounded solutions to semilinear telegraph equations of the form $\d^2_tu-\d^2_xu=\delta\d_tu+f_0(u)+f_1(t,x)$,
with $\delta>0$ and nonlinearities $f_0$ satisfying Landesman-Lazer conditions.

What concerns regularity of time-periodic solutions to nonautonomous problems, we know only our results \cite{KRsecond} (linear second-order equations) and \cite{KR_rezonance} (linear, semilinear, and quasilinear first-order systems). There it was shown that
the more nonresonance conditions 
are satisfied, the smoother the
solutions are.
In \cite{KR_IFT} we considered semilinear first-order systems of the form $\d_tu_j+a_j(x)\d_xu_j=f_j(t,x,u)$
and semilinear second-order equations of the form $\d^2_tu-a(x)\d^2_xu=f(t,x,u,\d_tu,\d_xu)$. There the coefficient functions $a$ and $a_j$ in the leading parts of the equations do not depend on time, and, therefore, the number of nonresonance conditions, which imply additional $n$ degrees of solutions smoothness, does not depend on $n$. Moreover, these few nonresonance conditions imply results of implicit function theorem type.

Time-periodic solutions to autonomous dissipative hyperbolic PDEs have been studied from various perspectives. We mention, in particular, \cite{KR_autonom} on the regularity of solutions, \cite{KR_Hopf1,KR_Hopf2,KP_Hopf1,KP_Hopf2} on Hopf bifurcation, and \cite{Quad} on degenerate Hopf bifurcation. 
Related problems involving external periodic forcing have been considered in \cite{ParEx} in the context of parametric excitation and in \cite{FFL} in the context of forced frequency locking.
Explicit nonresonance conditions or related spectral restrictions play an important role in \cite{KR_autonom,KR_Hopf1,KR_Hopf2,Quad,FFL}, although their precise form and purpose vary from one problem to another. In \cite{ParEx}, by contrast, parametric resonance is the phenomenon under investigation, while the analysis also involves certain frequency nondegeneracy conditions and a separate treatment of resonant cases.

\section{Transformation of the Second-Order Equation into a First-Order System}
\label{sec:FOS}
\renewcommand{\theequation}{{\thesection}.\arabic{equation}}
\setcounter{equation}{0}

\label{Fredholmness of the linearization}
\renewcommand{\theequation}{{\thesection}.\arabic{equation}}
\setcounter{equation}{0}
In what follows we will prove Theorem \ref{main}.
For that	 we will use the objects of Theorem \ref{main} and their properties, i.e. the natural number $n$, the functions $a,f,u_0$ and $u_1$ with \reff{acond}--\reff{fsmooth}, the characteristic functions $\tau_j$ (defined by \reff{char}),  and the solution
$u_* \in BC^2(\R \times [0,1])$ to \reff{eq:1.1},\reff{eq:1.2}, which for any $m=1,\ldots,n$ satisfies~\reff{rescond1}.

In this  section we transform the hyperbolic second-order equation \reff{eq:1.1} with boundary conditions \reff{eq:1.2} into the hyperbolic first-order system \reff{FOS} with boundary conditions \reff{bc}.

By means of the given solution $u_* \in BC^2(\R \times [0,1])$ to \reff{eq:1.1},\reff{eq:1.2},
we define functions $v_1,v_2 \in BC^{1}(\R\times [0,1])$ by
\beq
\label{vdef}
\left.
\begin{array}{l}
	v_1(t,x):=\d_tu_*(t,x)+a(t,x) \d_xu_*(t,x), \\
	v_2(t,x):=\d_tu_*(t,x)-a(t,x) \d_xu_*(t,x).
\end{array}
\right\}
\ee

\begin{lemma}\label{lem:FOS}
	For $t \in \R$ and $x \in [0,1]$,
	the functions $v_1$ and $v_2$ satisfy 
	the 
	first-order hyperbolic system
	\beq
	\label{FOS}
	\left.
	\begin{array}{l}
		\d_tv_1(t,x)-a(t,x)\d_xv_1(t,x)\\
		\quad =f(t,x,u_*(t,x),\d_tu_*(t,x),\d_xu_*(t,x))+\d_ta(t,x)
		\d_xu_*(t,x),\\
		\d_tv_2(t,x)+a(t,x)\d_xv_2(t,x)\\
		\quad=f(t,x,u_*(t,x),\d_tu_*(t,x),\d_xu_*(t,x))-\d_ta(t,x)\d_xu_*(t,x),  
	\end{array}
	\right\}
	\ee
	and the 
	boundary conditions
	\beq
	\label{bc}
	v_1(t,0)+v_2(t,0)=2u_0'(t),\quad v_1(t,1)+v_2(t,1)=2u'_1(t).
	\ee
	Moreover, if $v_1,v_2\in BC^{m+1}(\R \times [0,1])$ for certain $m \in \{1,2,\ldots,n\}$, then $u_*\in BC^{m+2}(\R \times [0,1])$.
\end{lemma}
\begin{proof}
	By  \reff{vdef}, we have
	\beq
	\label{KJ}
	\d_tu_*=\frac{v_1+v_2}{2},\quad\d_xu_*=\frac{v_1-v_2}{2a}.
	\ee
	Hence, \reff{eq:1.2} implies \reff{bc}.
	Moreover, by \reff{vdef}, we have
	\begin{eqnarray*}
		\d_tv_1=\d^2_tu_*+\d_ta\d_xu_*+a\d_t\d_xu_*, & \d_xv_1=\d_t\d_xu_*+\d_x(a \d_xu_*),\\ 
		\d_tv_2=\d^2_tu_*-\d_ta\d_xu_*-a\d_t\d_xu_*, & \d_xv_2= \d_t\d_xu_*-\d_x(a \d_xu_*).
	\end{eqnarray*}
	This yields
	\begin{eqnarray*}
		\d_tv_1-a\d_xv_1=\d_t^2u_*-a\d_x(a\d_xu_*)+\d_ta\d_xu_*,\\
		\d_tv_2+a\d_xv_2=\d_t^2u_*-a\d_x(a\d_xu_*)-\d_ta\d_xu_*.
	\end{eqnarray*}
	Hence, \reff{eq:1.1} implies \reff{FOS}.
	
	Now, suppose that $v_1,v_2\in BC^{m+1}(\R \times [0,1])$ for certain $m \in \{1,2,\ldots,n\}$.
	Then assumptions \reff{acond}--\reff{asmooth} and \reff{KJ} imply that
	$\d_tu_*,\d_xu_* \in BC^{m+1}(\R \times [0,1])$. Hence 
	$u_* \in C^{m+2}(\R \times [0,1])$.
	Since $u_*$ itself is bounded by assumption of Theorem~\ref{main}, we conclude that $u_* \in BC^{m+2}(\R \times [0,1])$.
\end{proof}

\section{Transformation of the First-Order System into a System of Functional Partial Integral Equations}
\label{sec:Inteq}
\renewcommand{\theequation}{{\thesection}.\arabic{equation}}
\setcounter{equation}{0}

In this section we integrate the first-order hyperbolic  system \reff{FOS} along its characteristics $\tau=\tau_j(\xi,t,x)$ (cf. \reff{char}),
thereby transforming the PDE  system~\reff{FOS} 
for the functions $v_1,v_2$ 
into the system \reff{sys1},\reff{sys2} below of functional partial integral equations for the functions $\d_tv_1,\d_tv_2$.

Because of \reff{FOS} and \reff{KJ}, we have for
$j=1,2$,
$t \in \R$, and $x \in [0,1]$ that
\begin{eqnarray*}
	&\displaystyle\frac{(-1)^j}{a(t,x)}\d_tv_j(t,x)+\d_xv_j(t,x)+
	\frac{\d_ta(t,x)}{2a(t,x)^2}    
	\Big(v_1(t,x)-v_2(t,x)\Big)&\\   
	&\displaystyle=\frac{(-1)^j}{a(t,x)}f(t,x,u_*(t,x),\d_tu_*(t,x),\d_xu_*(t,x)).&
\end{eqnarray*}
Hence, \reff{char}
yields for $t \in \R$ and $\xi,x \in [0,1]$ that
\begin{eqnarray}
	\label{ident}
	&&\frac{\dd}{\dd\xi}v_j(\tau_j(\xi,t,x),\xi)
	+\frac{\d_ta(\tau_j(\xi,t,x),\xi)}{2a(\tau_j(\xi,t,x),\xi)^2}  
	\Big(v_1(\tau_j(\xi,t,x),\xi)-v_2(\tau_j(\xi,t,x),\xi)\Big)
	\nonumber\\
	&&\qquad=\frac{(-1)^j}{a(\tau_j(\xi,t,x),\xi)}\d_tv_j(\tau_j(\xi,t,x),\xi)+\d_xv_j(\tau_j(\xi,t,x),\xi)\nonumber\\
	&&\qquad\;\;\;\;+\frac{\d_ta(\tau_j(\xi,t,x),\xi)}{2a(\tau_j(\xi,t,x),\xi)^2}  
	\Big(v_1(\tau_j(\xi,t,x),\xi)-v_2(\tau_j(\xi,t,x),\xi)\Big)
	\nonumber\\
	&&\qquad=(-1)^j\frac{f(s,\xi,u_*(s,\xi),\d_tu_*(s,\xi),\d_xu_*(s,\xi))}{a(s,\xi)}\Big|_{s=\tau_j(\xi,t,x)}.
\end{eqnarray}
Further, it follows easily from \reff{char} that
\begin{eqnarray}
	\label{dttau1}
	&&\d_t\tau_j(\xi,t,x)=\exp\left( (-1)^{j}\int_\xi^x\frac{\d_ta(\tau_j(\eta,t,x),\eta)}{a(\tau_j(\eta,t,x),\eta)^2}\dd\eta\right),\\
	\label{dxtau1}
	&&\d_x\tau_j(\xi,t,x)=-\frac{(-1)^j}{a(t,x)}\exp\left( (-1)^{j}\int_\xi^x\frac{\d_ta(\tau_j(\eta,t,x),\eta)}{a(\tau_j(\eta,t,x),\eta)^2}\dd\eta\right).
\end{eqnarray}
Hence, assumptions 
\reff{acond}--\reff{asmooth} imply that
\beq
\label{tausmooth}
\tau_j \in C^{n+1}([0,1]\times\R\times [0,1]) \; \mbox{ and }\; \d_\xi\tau_j,\d_t\tau_j,\d_x\tau_j \in BC^{n}([0,1]\times\R\times [0,1]).
\ee

Because $\d_t\tau_j(\xi,t,x)$ is positive
and since the right-hand side of \reff{ident} is differentiable with respect to $t$, we may differentiate it with respect to $t$ and then divide  by $\d_t\tau_j(\xi,t,x)$. This yields
\begin{eqnarray}
	\label{rhs}
	&&(-1)^j\left[\frac{f_1(s,\xi)}{a(s,\xi)}+\frac{f_3(s,\xi)}{a(s,\xi)}\d_tu_*(s,\xi)
	+\frac{f_4(s,\xi)}{a(s,\xi)}\d^2_tu_*(s,\xi) 
	+\frac{f_5(s,\xi)}{a(s,\xi)}\d_t\d_xu_*(s,\xi)\right.\nonumber\\
	&&\ \quad\qquad\left.-\frac{\d_ta(s,\xi)}{a(s,\xi)^2}
	f(s,\xi,u_*(s,\xi),\d_tu_*(s,\xi),\d_xu_*(s,\xi))
	\right]_{s=\tau_j(\xi,t,x)}
\end{eqnarray}
with functions $f_k:\R \times [0,1]\to \R$, $k\in\{1,3,4,5\}$, defined by 
\begin{eqnarray*}
	&&f_1(s,\xi):=\d_tf(s,\xi,u_*(s,\xi),\d_tu_*(s,\xi),\d_xu_*(s,\xi)),\\
	&&f_3(s,\xi):=\d_uf(s,\xi,u_*(s,\xi),\d_tu_*(s,\xi),\d_xu_*(s,\xi)),\\
	&&f_4(s,\xi):=\d_vf(s,\xi,u_*(s,\xi),\d_tu_*(s,\xi),\d_xu_*(s,\xi)),\\
	&&f_5(s,\xi):=\d_wf(s,\xi,u_*(s,\xi),\d_tu_*(s,\xi),\d_xu_*(s,\xi)),
\end{eqnarray*}
where $\d_tf, \d_uf, \d_vf$ and $\d_wf$ are the partial derivarives of the function $f$ with respect to its first, third, fourth and fifth variables, which are called $t,u,v$ and $w$ (this notion is used already  in \reff{F1def} and \reff{F2def}).
Remark that the assumptions \reff{n} and \reff{fsmooth} imply 
the following property:
\beq
\label{fksmooth}
\mbox{If $m\in \{1,\ldots,n\}$ 
	and $u_* \in BC^{m+1}(\R\times [0,1])$, then $f_k \in BC^{m}([0,1]\times\R)$.}
\ee
Further, because of \reff{KJ}, we have
\begin{eqnarray*}
	\d^2_tu_*&\displaystyle=&\displaystyle\frac{\d_tv_1+\d_tv_2}{2},\\
	\d_t\d_xu_*&\displaystyle=&\frac{1}{2}\left(\frac{\d_tv_1-\d_tv_2}{a}-\frac{\d_ta}{a^2}(v_1-v_2)\right)=
	\frac{\d_tv_1-\d_tv_2}{2a}-\frac{\d_ta}{a}\d_xu_*.
\end{eqnarray*}
Hence, \reff{rhs} equals to
\begin{eqnarray}
	(-1)^j\bigg[&\displaystyle\frac{1}{2}\left(\frac{f_4(s,\xi)}{a(s,\xi)}+\frac{f_5(s,\xi)}{a(s,\xi)^2}\right)\d_tv_1(s,\xi)
	+\frac{1}{2}
	\left(\frac{f_4(s,\xi)}{a(s,\xi)}-\frac{f_5(s,\xi)}{a(s,\xi)^2}\right)\d_tv_2(s,\xi)\nonumber\\
	&\displaystyle+
	\frac{f_1(s,\xi)}{a(s,\xi)}+\frac{f_3(s,\xi)}{a(s,\xi)}\d_tu_*(s,\xi)
	-\frac{\d_ta(s,\xi)}{a(s,\xi)^2}\Big(f_5(s,\xi)\d_xu_*(s,\xi)\nonumber\\
	&+f(s,\xi,u_*(s,\xi),\d_tu_*(s,\xi),\d_xu_*(s,\xi))\Big)
	\bigg]_{s=\tau_j(\xi,t,x)}.\label{rhs1}
\end{eqnarray}

Since the right-hand side of \reff{ident} is differentiable with respect to $t$, so is its left-hand side. The corresponding derivative of the latter, divided by $\d_t\tau_j(\xi,t,x)$,  is given by
\begin{eqnarray}
	&&\displaystyle\frac{\dd}{\dd\xi}\d_tv_j(\tau_j(\xi,t,x),\xi)+
	\left[
	\frac{\d_ta(s,\xi)}{2a(s,\xi)^2}
	\Big(\d_tv_1(s,\xi)-\d_tv_2(s,\xi)\right.\nonumber\\ [3mm]
	&&\left.\displaystyle+\left(\frac{\d^2_ta(s,\xi)}{2a(s,\xi)^2}-
	\frac{\d_ta(s,\xi)^2}{a(s,\xi)^3}\right)
	\Big(v_1(\tau_j(s,\xi)-v_2(s,\xi)\Big)\right]_{s=\tau_j(\xi,t,x)}.
	\label{lhs}
\end{eqnarray}
Equating the expressions in \reff{rhs1} and \reff{lhs}, 
we obtain
\beq
\label{linODE}
\frac{\dd}{\dd\xi}\d_tv_j(\tau_j(\xi,t,x),\xi)=
\sum_{k=1}^2a_{jk}(\xi,t,x)\d_tv_k(\tau_j(\xi,t,x),\xi)+a_j(\xi,t,x),
\ee
where (cf. the definitions \reff{F1def} and \reff{F2def})
\begin{eqnarray}
	\label{al1}
	a_{11}(\xi,t,x)&:=&\frac{1}{2}\left[-\frac{\d_ta(s,\xi)}{a(s,\xi)^2}-
	\frac{f_4(s,\xi)}{a(s,\xi)}-\frac{f_5(s,\xi)}{a(s,\xi)^2}
	\right]_{s=\tau_1(\xi,t,x)}\nonumber\\
	&=&\Big[-\frac{\d_ta(s,\xi)}{2a(s,\xi)^2}
	+\phi_1^{u_*}(s,\xi)\Big]_{s=\tau_1(\xi,t,x)}
\end{eqnarray}
and, similarly,
\begin{eqnarray}
	\label{al2}
	a_{22}(\xi,t,x)&:=&
	\Big[\frac{\d_ta(s,\xi)}{2a(s,\xi)^2}-\phi_2^{u_*}(s,\xi)\Big]_{s=\tau_2(\xi,t,x)},\\
	a_{12}(\xi,t,x)&:=&
	\Big[\frac{\d_ta(s,\xi)}{2a(s,\xi)^2}+\phi_2^{u_*}(s,\xi)\Big]_{s=\tau_1(\xi,t,x)},\nonumber\\
	a_{21}(\xi,t,x)&:=&
	\Big[-\frac{\d_ta(s,\xi)}{2a(s,\xi)^2}-\phi_1^{u_*}(s,\xi)\Big]_{s=\tau_2(\xi,t,x)},\nonumber
\end{eqnarray}
while
\begin{eqnarray*}
	&\displaystyle a_{j}(\xi,t,x):=
	(-1)^j\left[
	\frac{f_1(s,\xi)}{a(s,\xi)}+\frac{f_3(s,\xi)}{a(s,\xi)}\d_tu_*(s,\xi)
	\right.&\nonumber\\
	&\displaystyle\left.-\frac{\d_ta(s,\xi)}{a(s,\xi)^2}\Big(f_5(s,\xi)\d_xu_*(s,\xi)
	+f(s,\xi,u_*(s,\xi),\d_tu_*(s,\xi),\d_xu_*(s,\xi))\Big)
	\right]_{s=\tau_j(\xi,t,x)}&\\
	&\displaystyle
	+\left[\left(\frac{2\d_ta(s,\xi)^2}{a(s,\xi)^2}-
	\frac{\d_t^2a(s,\xi)}{a(s,\xi)}\right)\d_xu_*(s,\xi)\right]_{s=\tau_j(\xi,t,x)}.&
\end{eqnarray*}
Now, \reff{acond}--\reff{asmooth}, \reff{fsmooth},  \reff{tausmooth}, and \reff{fksmooth}
imply
the following property:
\beq
\label{alsmooth}\left.
\begin{array}{l}
	\mbox{If $m\in \{1,\ldots,n\}$ and
		$u_* \in BC^{m+1}(\R\times [0,1])$,}\\
	\mbox{then $a_{jk},a_j \in BC^{m}([0,1]\times\R\times [0,1])$.}
\end{array}
\right\}
\ee
In particular, the assumption $u_* \in BC^2(\R\times [0,1])$ of Theorem \ref{main} implies that the functions $a_{jk}$ and $a_j$ belong to  $BC^1([0,1]\times\R\times [0,1])$.

System \reff{linODE} is a first-order linear ODE system with respect to the functions $\xi\mapsto \d_tv_j(\tau_j(\xi,t,x),\xi)$. Applying the variation of constants formula from $\xi=0$ to $\xi=x$ for $j=1$  
and from $\xi=1$ to $\xi=x$ for $j=2$, we obtain
\begin{eqnarray}
	\d_tv_1(t,x)-\d_tv_1(\tau_1(0,t,x),0)\exp \int_0^x
	a_{11}(\xi,t,x)\dd\xi\nonumber\\
	\label{sys1}
	=\int_0^x \exp \int_\xi^x
	a_{11}(\eta,t,x))\dd\eta\,\Big(a_{12}(\xi,t,x)\d_tv_2(\tau_1(\xi,t,x),\xi)+a_1(\xi,t,x)\Big)\dd\xi,\\
	\d_tv_2(t,x)-\d_tv_2(\tau_2(1,t,x),1)\exp \int^x_1
	a_{22}(\xi,t,x)\dd\xi\nonumber\\
	\label{sys2}
	=\int^x_1 \exp \int^x_\xi
	a_{22}(\eta,t,x)\dd\eta\,\Big(a_{21}(\xi,t,x)\d_tv_1(\tau_2(\xi,t,x),\xi)+a_2(\xi,t,x)\Big)\dd\xi.
\end{eqnarray}
System \reff{sys1},\reff{sys2} is a system of two functional partial integral equations  for the functions $\d_tv_1$ and $\d_tv_2$ (cf., e.g. \cite{Appell1} for the notion of partial integral equations). In the next section we will use it in order to prove 
Theorem~\ref{main}.

\section{Proof of Theorem \ref{main}}
\label{Fredholmness of the linearization1}
\renewcommand{\theequation}{{\thesection}.\arabic{equation}}
\setcounter{equation}{0}

In this section we show that 
the system \reff{sys1},\reff{sys2} of functional partial integral equations for the functions $\d_tv_1$ and 
$\d_tv_2$
is smoothing 
if the  system \reff{sysbc3},\reff{sysbc4} 
of linear functional equations for
the functions $\d_tv_1(\cdot,1)$ and $\d_tv_2(\cdot,0)$
is smoothing.

For $j,k=1,2$, we introduce linear bounded operators $A_j,B_{jk} \in \LL(BC(\R \times [0,1]))$
and functions $c_j \in BC^1(\R \times [0,1])$ by
\begin{eqnarray*}
	\mbox{$[A_1w](t,x)$}&:=&w(\tau_1(0,t,x),0)\exp \int_0^x
	a_{11}(\xi,t,x)\dd\xi,\\
	\mbox{$[A_2w](t,x)$}&:=&w(\tau_2(1,t,x),1)\exp \int^x_1
	a_{22}(\xi,t,x)\dd\xi,\\
	\mbox{$[B_{12}w](t,x)$}&:=&\int_0^x \exp \int_\xi^x
	a_{11}(\eta,t,x)\dd\eta \;a_{12}(\xi,t,x)w(\tau_1(\xi,t,x),\xi)\dd\xi,\\
	\mbox{$[B_{21}w](t,x)$}&:=&\int^x_1 \exp \int^x_\xi
	a_{22}(\eta,t,x)\dd\eta\;a_{21}(\xi,t,x)w(\tau_2(\xi,t,x),\xi)\dd\xi,\\
	c_1(t,x)&:=&\int_0^x \exp \int_\xi^x
	a_{11}(\eta,t,x)\dd\eta\;a_1(\xi,t,x)\dd\xi,\\
	c_2(t,x)&:=&\int^x_1 \exp \int^x_\xi
	a_{22}(\eta,t,x)\dd\eta\;a_2(\xi,t,x)\dd\xi.
\end{eqnarray*}
With this notation, the system \reff{sys1}, \reff{sys2}
takes the following equivalent operator form:
\begin{eqnarray*}
	\d_tv_1-A_1\d_tv_1=B_{12}\d_tv_2+c_1,\\
	\d_tv_2-A_2\d_tv_2=B_{21}\d_tv_1+c_2.
\end{eqnarray*}
Hence,
\beq
\label{opeq}
\left.
\begin{array}{l}
	\d_tv_1-A_1\d_tv_1=B_{12}\Big(A_2\d_tv_2+B_{21}\d_tv_1+c_2\Big)
	+c_1,\\
	\d_tv_2-A_2\d_tv_2=B_{21}\Big(A_1\d_tv_1+B_{12}\d_tv_2+c_1\Big)
	+c_2.
\end{array}
\right\}
\ee
\begin{lemma}\label{ABlem}
	For each  $m=1,2,\ldots,n$, the following implication holds:
	If $v_1,v_2 \in BC^m(\R\times [0,1])$, then
	\begin{eqnarray*}
		&&B_{12}\Big(A_2\d_tv_2+B_{21}\d_tv_1+c_2\Big)
		+c_1\in BC^{m}(\R\times [0,1]),\\
		&&B_{21}\Big(A_1\d_tv_1+B_{12}\d_tv_2+c_1\Big)
		+c_2\in BC^{m}(\R\times [0,1]).
	\end{eqnarray*}
\end{lemma}
\begin{proof}
	Take $m \in \{1,2,\ldots,n\}$, and suppose that $v_1,v_2 \in BC^m(\R\times [0,1])$. Then Lemma \ref{lem:FOS} implies that 
	$u_* \in BC^{m+1}(\R\times [0,1])$.
	Hence, \reff{alsmooth}
	and the definitions of the function
	$c_j$ and  the operators $B_{jk}$ yield that
	$$
	c_j, B_{jk}c_k \in BC^m(\R\times [0,1]).
	$$
	
	Now, let us show that $B_{12}B_{21}\d_tv_1 \in BC^m(\R\times [0,1])$.
	By the definition of the operators $B_{jk}$, we have 
	\begin{eqnarray}
		[B_{12}B_{21}\d_tv_1](t,x)&=&\int_0^x\dd\xi \int_\xi^1 \dd\eta\;\beta(\xi,\eta,t,x)\d_tv_1(\tau_2(\eta,\tau_1(\xi,t,x),\xi),\eta)\nonumber\\
		&=&\int_0^x\dd\eta\int_0^\eta \dd\xi\;\beta(\xi,\eta,t,x)\d_tv_1(\tau_2(\eta,\tau_1(\xi,t,x),\xi),\eta)
		\label{BB}
	\end{eqnarray}
	with 
	\begin{eqnarray*}
		\beta(\xi,\eta,t,x)&:=&
		a_{12}(\xi,t,x)a_{21}(\eta,\tau_1(\xi,t,x),\xi)\\  &&\displaystyle\times
		\exp \left(\int_\xi^xa_{11}(\zeta,t,x)\dd\zeta
		-\int_x^\eta a_{22}(\zeta,\tau_1(\xi,t,x),\xi)\dd\zeta\right).
	\end{eqnarray*}
	The regularity $u_* \in BC^{m+1}(\R\times [0,1])$, together with  \reff{tausmooth} and 
	\reff{alsmooth},  implies that
	\beq
	\label{besmooth}
	\beta \in BC^{m}([0,1]^2 \times \R\times [0,1]).
	\ee
	In particular, 
	$\beta \in  BC^1([0,1]^2\times \R\times [0,1])$.
	
	We change the integration variable $\xi$ in the inner integral in \reff{BB} to
	$$
	\zeta=\Phi(\xi,\eta,t,x):=\tau_2(\eta,\tau_1(\xi,t,x),\xi).
	$$ 
	Due to \reff{tausmooth}, we have 
	$$
	\Phi\in C^{n+2}([0,1]^2\times \R\times [0,1])
	\mbox{ and }
	\d_\xi\Phi,\d_\eta\Phi,\d_t\Phi,\d_x\Phi
	\in BC^{n+1}([0,1]^2\times \R\times [0,1]).
	$$
	Moreover,  \reff{dttau1} and \reff{dxtau1} imply that´
	\begin{eqnarray}
		\d_\xi\Phi(\xi,\eta,t,x)&=&
		\d_t\tau_2(\eta,\tau_1(\xi,t,x),\xi)\d_\xi\tau_1(\xi,t,x)+\d_x\tau_2(\eta,\tau_1(\xi,t,x),\xi)\nonumber\\
		\label{dPhi}
		&=&-\frac{2}{a(\tau_1(\xi,t,x),\xi)}
		\exp\int_\eta^\xi\frac{\d_ta(\tau_2(\rho,\tau_1(\xi,t,x),\xi),\rho)}{a(\tau_2(\rho,\tau_1(\xi,t,x),\xi),\rho)^2}\dd\rho.
	\end{eqnarray}
	Hence, the functions $\Phi(\cdot,\eta,t,x)$ are bijective from $\R$ onto $\R$. Denote $\Psi(\cdot,\eta,t,x):=
	\Phi(\cdot,\eta,t,x)^{-1}$.
	Using \reff{BB},
	we get 
	\beq
	\label{intop}
	[B_{12}B_{21}\d_tv_1](t,x)
	=\int_0^x\dd\eta\int_{\Phi(0,\eta,t,x)}^{\Phi(\eta,\eta,t,x)}
	\dd\zeta\;\beta\!\left(\Psi(\zeta,\eta,t,x),\eta,t,x\right)\d_tv_1(\zeta,\eta).
	\ee
	Therefore, \reff{besmooth} 
	yields that
	$B_{12}B_{21}\d_tv_1 \in BC^m(\R\times [0,1])$, as needed.
	Here we have used that, by \reff{dPhi}, the length of the integration interval of the inner integral in \reff{intop} is 
	\begin{eqnarray*}
		&\Phi(0,\eta,t,x)-\Phi(\eta,\eta,t,x)&\\
		&\displaystyle\quad=\int_0^1\frac{2}{a(\tau_1(\xi,t,x),\xi)}
		\left(\exp\int_\eta^\xi\frac{\d_ta(\tau_2(\rho,\tau_1(\xi,t,x),\xi),\rho)}{a(\tau_2(\rho,\tau_1(\xi,t,x),\xi),\rho)^2}\dd\rho\right)\dd\xi&
	\end{eqnarray*}
	and, hence, uniformly bounded for $\eta,x \in [0,1]$ and $t \in \R$. 
	
	Similarly one shows that $B_{21}B_{12}\d_tv_2 \in BC^m(\R\times [0,1])$.

	Finally, we show that 
	$B_{12}A_2\d_tv_2$ and $B_{21}A_1\d_tv_1$ belong to $BC^m(\R\times [0,1])$.
	We consider $B_{12}A_2\d_tv_2$ (the term $B_{21}A_1\d_tv_1$ can be treated analogously) .
	Proceeding as above, we obtain
	\beq
	\label{BA}
	[B_{12}A_2\d_tv_2](t,x)=\int_0^x\gamma(\xi,t,x)\d_tv_2(\tau_2(1,\tau_1(\xi,t,x),1)\dd\xi
	\ee
	with certain function $\gamma:[0,1]\times \R \times [0,1]\to \R$,
	which belongs to $BC^{m}([0,1] \times \R\times [0,1])$, if $u_*$ 
	belongs to $BC^{m+1}(\R\times [0,1])$.
	Making the change of integration variable~$\xi$ to
	$\zeta=\tau_2(1,\tau_1(\xi,t,x),1)$
	in \reff{BA}, we obtain the desired result.
	
\end{proof}
\begin{rem}\rm
	Contrary to the operators $B_{jk}$, which are partial integral operators and, hence, not smoothing, in general, the product $B_{12}B_{21}$ (cf. \!\reff{intop})
	is a ``normal'' integral operator and, hence, smoothing, in general.
\end{rem}

\begin{lemma}\label{wlem}
	For all  $m=1,2,\ldots,n$, the following implication holds:
	If $v_1,v_2 \in BC^m(\R\times [0,1])$ and 
	$
	\d_tv_1-A_1\d_tv_1, \d_tv_2-A_2\d_tv_2
	\in BC^{m}(\R\times [0,1])$,
	then $\d_tv_1,\d_tv_2 \in BC^{m}(\R\times [0,1])$. 
\end{lemma}

\begin{proof}
	Take $m\in\{1,2,\ldots,n\}$ and suppose that  $v_1,v_2 \in BC^m(\R\times [0,1])$ and that
	\beq
	\label{gdef}
	\left.
	\begin{array}{ll}
		g_1:=
		\d_tv_1-A_1\d_tv_1\in BC^{m}(\R\times [0,1]),\\
		g_2:=\d_tv_2-A_2\d_tv_2
		\in BC^{m}(\R\times [0,1]).
	\end{array}
	\right\}
	\ee
	Equivalently, for all $t \in \R$ and $x \in [0,1]$, it holds
	\begin{eqnarray}
		\label{sysb1}
		&&\d_tv_1(t,x)-\d_tv_1(\tau_1(0,t,x),0)\exp \int_0^x
		a_{11}(\xi,t,x)\dd\xi=g_1(t,x),\\
		\label{sysb2}
		&&\d_tv_2(t,x)-\d_tv_2(\tau_2(1,t,x),1)\exp \int^x_1
		a_{22}(\xi,t,x)\dd\xi=g_2(t,x).
	\end{eqnarray}
	Substituting the boundary conditions~\reff{bc}, we obtain
	\begin{eqnarray}
		\label{sysbc1}
		&&
		\d_tv_1(t,x)+\d_tv_2(\tau_1(0,t,x),0)\exp \int_0^x
		a_{11}(\xi,t,x)\dd\xi=\bar g_1(t,x),\\
		\label{sysbc2}
		&&
		\d_tv_2(t,x)+\d_tv_1(\tau_2(1,t,x),1)\exp \int^x_1
		a_{22}(\xi,t,x)\dd\xi=\bar g_2(t,x),
	\end{eqnarray}
	where
	$\bar g_1$ and $\bar g_2$  defined by
	\begin{eqnarray*}
		&&\bar g_1(t,x):=g_1(t,x)+2u_0'(\tau_1(0,t,x))\exp \int_0^x
		a_{11}(\xi,t,x)\dd\xi,\\
		&&\bar g_2(t,x):=g_2(t,x)+2u_1'(\tau_2(1,t,x))\exp \int^x_1
		a_{22}(\xi,t,x)\dd\xi.
	\end{eqnarray*}
	By Lemma \ref{lem:FOS}, we have  $u_* \in BC^{m+1}(\R \times [0,1])$. 
	Hence, \reff{n}, \reff{bsmooth},
	\reff{alsmooth}, and \reff{gdef} imply that 
	\beq
	\label{gsmooth}
	a_{jk} \in BC^{m}([0,1]\times\R \times [0,1]) \mbox{ and }
	\bar  g_1, \bar  g_2 \in BC^{m}(\R\times [0,1]).
	\ee
	
	Now, to prove the lemma, i.e. to show that $\d_tv_1$ and $\d_tv_2$ belong to 
	$BC^{m}(\R\times [0,1])$, it sufficies 
	to show that
	\beq
	\label{suff}
	\d_tv_1(\cdot,1)\in BC^{m}(\R) \quad\mbox{ or }\quad
	\d_tv_2(\cdot,0) \in BC^{m}(\R).
	\ee
	Indeed, 
	if $\d_tv_1(\cdot,1)\in BC^{m}(\R)$, then \reff{sysbc2} and \reff{gsmooth}
	yield that
	$\d_tv_2\in BC^{m}(\R\times [0,1])$ and, hence, \reff{sysbc1} implies that
	$\d_tv_1\in BC^{m}(\R\times [0,1])$. Similarly, if $\d_tv_2(\cdot,0)\in BC^{m}(\R)$, then \reff{sysbc1} and \reff{gsmooth} yield that
	$\d_tv_1\in BC^{m}(\R\times [0,1])$ and, hence, \reff{sysbc2} implies that
	$\d_tv_2\in BC^{m}(\R\times [0,1])$.
	
	In order to prove \reff{suff}, we set $x=1$ in \reff{sysbc1} and $x=0$ in \reff{sysbc2}, and obtain
	\begin{eqnarray}
		\label{sysbc3}
		&&
		\d_tv_1(t,1)+\d_tv_2(\tau_1(0,t,1),0)\exp \int_0^1
		a_{11}(\xi,t,1)\dd\xi=\bar g_1(t,1),\\
		\label{sysbc4}
		&&
		\d_tv_2(t,0)+\d_tv_1(\tau_2(1,t,0),1)\exp \int^0_1
		a_{22}(\xi,t,0)\dd\xi=\bar g_2(t,0).
	\end{eqnarray}
	
	Since $v_j \in BC^m(\R \times [0,1])$ and  \reff{gsmooth} holds, 
	we may differentiate  equations \reff{sysbc3} and \reff{sysbc4} $m-1$ times with respect to~$t$. Applying Lemma \ref{abstract}, we obtain
	\beq\label{sysbc5}
	\begin{array}{ll}
		\displaystyle\d^m_tv_1(t,1)+\d^m_tv_2(\tau_1(0,t,1),0)
		\d_t\tau_1(0,t,1)^{m-1}
		\exp \int_0^1
		a_{11}(\xi,t,1)\dd\xi=\bar  g_{1,m}(t),\\ [3mm]
		\displaystyle\d^m_tv_2(t,0)+\d^m_tv_1(\tau_2(1,t,0),1)
		\d_t\tau_2(1,t,0)^{m-1}
		\exp \int^0_1
		a_{22}(\xi,t,0)\dd\xi=\bar  g_{2,m}(t),
	\end{array}
	\ee
	with certain functions $\bar  g_{1,m},\bar  g_{2,m} \in BC^1(\R)$.

	We will prove \reff{suff} by showing that
	$\d^m_tv_1(\cdot,1),\d^m_tv_2(\cdot,0) \in BC^1(\R)$. To this end, we apply Lemma \ref{abstract1} to  system \reff{sysbc5} with functions $w_j\in BC(\R)$, $\rho_j \in BC^1(\R)$, and $\sigma_j \in C^2(\R)$ with $\sigma_j' \in BC^1(\R)$ (cf. \reff{tausmooth}), which are defined by
	\begin{eqnarray*}
		&&w_1(t):=\d^m_tv_1(t,1),\; w_2(t):=\d^m_tv_2(t,0),\,
		\sigma_1(t):=\tau_1(0,t,1),\;\sigma_2(t):=\tau_2(1,t,0),\nonumber\\
		&&\rho_1(t):=\d_t\tau_1(0,t,1)^{m-1}
		\exp \int_0^1
		a_{11}(\xi,t,1)\dd\xi,\nonumber\\
		&&\rho_2(t):=\d_t\tau_2(1,t,0)^{m-1}
		\exp \int^0_1
		a_{22}(\xi,t,0)\dd\xi,\\
		&&h_j(t):=\bar g_{j,m}(t).
	\end{eqnarray*}
	Using these definitions, we obtain
	\begin{eqnarray*}
		&&\rho_1(t) \rho_2(\sigma_1(t))\sigma'_1(t) \sigma'_2(\sigma_1(t))\\
		&&\ \ =\d_t\tau_1(0,t,1)^{m}\d_t\tau_2(1,\tau_1(0,t,1),0)^{m}
		\exp \int_0^1\Big(
		a_{11}(\xi,t,1)
		-a_{22}(\xi,\tau_1(0,t,1),0)
		\Big)\dd\xi,
		\\ [2mm]
		&&\rho_1(\sigma_2(t))\rho_2(t)\sigma'_1(\sigma_2(t)) \sigma'_2(t)\\
		&&\ \ =\d_t\tau_1(0,\tau_2(1,t,0),1)^{m}\d_t\tau_2(1,t,0)^{m}
		\exp \int_0^1\Big(
		a_{11}(\xi,\tau_2(1,t,0),1)
		-a_{22}(\xi,t,0)
		\Big)\dd\xi.
	\end{eqnarray*}
	But \reff{dttau1} implies that
	\begin{eqnarray*}
		&&\d_t\tau_1(0,t,1)^{m}\d_t\tau_2(1,\tau_1(0,t,1),0)^{m}\\
		&&\quad=\exp \left(-m\int_0^1\left(\frac{\d_ta(\tau_1(\xi,t,1),\xi)}{a(\tau_1(\xi,t,1),\xi)^2}+\frac{\d_ta(\tau_2(\xi,\tau_1(0,t,1),0),\xi)}{a(\tau_2(\xi,\tau_1(0,t,1),0),\xi)^2}\right)\dd\xi\right),\\ [2mm]
		&&\d_t\tau_1(0,\tau_2(1,t,0),1)^{m}\d_t\tau_2(1,t,0)^{m}\\
		&&\quad=\exp\left(-m\int_0^1\left(\frac{\d_ta(\tau_1(\xi,\tau_2(1,t,0),1),\xi)}{a(\tau_1(\xi,\tau_2(1,t,0),1),\xi)^2}+
		\frac{\d_ta(\tau_2(\xi,t,0),\xi)}{a(\tau_2(\xi,t,0),\xi)^2}\right)\dd\xi\right),
	\end{eqnarray*}
	and \reff{al1} and \reff{al2} imply that
	\begin{eqnarray*}
		&&a_{11}(\xi,t,1)
		-a_{22}(\xi,\tau_1(0,t,1),0)\\
		&&\ \ =\Big[-\frac{\d_ta(s,\xi)}{2a(s,\xi)^2}+\phi_1^{u_*}(s,\xi)\Big]_{
			s=\tau_1(\xi,t,1)}+
		\Big[-\frac{\d_ta(s,\xi)}{2a(s,\xi)^2}+\phi_2^{u_*}(s,\xi)\Big]_{
			s=\tau_2(\xi,\tau_1(0,t,1),0)}
	\end{eqnarray*}
	and
	\begin{eqnarray*}
		&&a_{11}(\xi,\tau_2(1,t,0),1)
		-a_{22}(\xi,t,0)\\
		&&\ \ =\Big[-\frac{\d_ta(s,\xi)}{2a(s,\xi)^2}+\phi_1^{u_*}(s,\xi)\Big]_{
			s=\tau_1(\xi,\tau_2(1,t,0),1)}+
		\Big[-\frac{\d_ta(s,\xi)}{2a(s,\xi)^2}+\phi_2^{u_*}(s,\xi)\Big]_{
			s=\tau_2(\xi,t,0)}.
	\end{eqnarray*}
	Therefore, by  definitions \reff{p1def}--\reff{all2def},
	we obtain
	\begin{eqnarray*}
		&&\ln \Big(\rho_1(t) \rho_2(\sigma_1(t))\sigma'_1(t) \sigma'_2(\sigma_1(t))\Big)
		=\vp_1^{u_*}(t)-\left(m+\frac{1}{2}\right)
		\al_1(t),\\
		&&\ln \Big(\rho_1(\sigma_2(t))\rho_2(t)\sigma'_1(\sigma_2(t)) \sigma'_2(t)\Big)=
		\vp_2^{u_*}(t)-\left(m+\frac{1}{2}\right)
		\al_2(t).
	\end{eqnarray*}
	Hence, Lemma~\ref{abstract1}, applied to system
	\reff{sysbc5}, yields \reff{suff}.
\end{proof}

To complete the proof of Theorem~\ref{main},
we show by induction on $m$ that 
$u_* \in BC^{m+2}(\R \times [0,1])$ for any $m=1,\ldots,n$.

We start with the base case: $m=1$. Under the assumption $u_*\in BC^2(\R \times [0,1])$, it follows from Lemma \ref{ABlem} that the right-hand sides of the system \reff{opeq} belong to $BC^1(\R \times [0,1])$. 
Hence, Lemma \ref{wlem} yields that $\d_tv_1,\d_tv_2 \in BC^1(\R \times [0,1])$. Therefore, \reff{FOS} yields that also $\d_xv_1,\d_xv_2 \in BC^1(\R \times [0,1])$. Hence, $v_1,v_2 \in C^2(\R \times [0,1])$. 
However, \reff{KJ} and the assumption $u_*\in BC^2(\R \times [0,1])$  imply that
$v_1$ and $v_2$ are bounded, and hence $v_1,v_2 \in BC^2(\R \times [0,1])$. 
Then, Lemma \ref{lem:FOS} implies that $u_*\in BC^3(\R \times [0,1])$.

Now, we do the inductive step. The inductive assumption is $u_* \in BC^{m+1}(\R \times [0,1])$ for some $m\in\{1,\ldots,n\}$. From Lemma \ref{ABlem} it follows that the right-hand sides of system \reff{opeq} belong to $BC^{m}(\R \times [0,1])$, 
and from Lemma \ref{wlem} follows  that $\d_tv_1,\d_tv_2 \in BC^{m}(\R \times [0,1])$. Therefore, \reff{FOS} yields that $\d_xv_1,\d_xv_2 \in BC^{m}(\R \times [0,1])$. 
Since $v_1$ and $v_2$ are bounded, we obtain $v_1,v_2 \in BC^{m+1}(\R \times [0,1])$. Hence, Lemma \ref{lem:FOS} implies that $u_*\in BC^{m+2}(\R \times [0,1])$, as desired.

\section{Appendix}
\label{App}
\renewcommand{\theequation}{{\thesection}.\arabic{equation}}
\setcounter{equation}{0}
This appendix establishes a regularity result for systems of functional equations.
\begin{lemma}
	\label{abstract}
	For every $m \in \N$ and all functions $\sigma \in BC^m(\R)$ and $\tau \in C^{m+1}(\R)$ with $\tau' \in BC^{m-1}(\R)$, the following holds: For every $l \in \{1,2,\ldots,m\}$ and $k \in \{0,1,\ldots,l-1\}$, there exists a function $\rho_{k,l} \in BC^{m-l}(\R)$ such that, for all $w \in BC^l(\R)$, we have
	\beq
	\label{Aprime}
	\left(\sigma(w \circ \tau)\right)^{(l)}(t)=\sigma(t)\tau'(t)^lw^{(l)}(\tau(t))+\sum_{k=0}^{l-1}\rho_{k,l}(t)w^{(k)}(t)
	\quad\mbox{ for all } t \in \R.
	\ee
\end{lemma} 
\begin{proof}
	We proceed by induction on $l$.  For the base case $l=1$ we have
	$$
	(\sigma(w\circ \tau))'(t)=\sigma(t)\tau'(t)w'(\tau(t))
	+\sigma'(t)w(\tau(t)),
	$$
	i.e. \reff{Aprime} is true for $\rho_{0,1}=\sigma'\in BC^{m-1}(\R)$.
	
	Now, let us do the inductive step. Suppose that \reff{Aprime} is true for a certain $l\in \{1,2,\ldots,m-1\}$
	and with certain functions $\rho_{k,l} \in BC^{m-l}(\R)$.
	It follows that
	\begin{eqnarray*} 
		&\displaystyle(\sigma(w\circ \tau))^{(l+1)}(t)=
		\frac{d}{dt}
		\left(\sigma(t)\tau'(t)^lw^{(l)}(\tau(t))+\sum_{k=0}^{l-1}\rho_{k,l}(t)w^{(k)}(s)\right)\\
		&\displaystyle\qquad=\sigma(t)\tau'(t)^{l+1}w^{(l+1)}(\tau(t))
		+\Big(\sigma'(t)\tau'(t)^l+l\sigma(t)\tau'(t)^{l-1}\tau''(t)\Big)w^{(l)}(\tau(t))\\
		&\displaystyle\qquad\quad+\sum_{k=0}^{l-1}\Big(\rho'_{k,l}(t)w^{(k)}(t)+\rho_{k,l}(t)w^{(k+1)}(t)\Big)\\
		&\displaystyle\qquad=\sigma(t)\tau'(t)^{l+1}w^{(l+1)}(\tau(t))
		+\sum_{k=0}^{l}\rho_{k,l+1}(t)w^{(k)}(t),
	\end{eqnarray*}
	where the new functions $\rho_{k,l+1} \in BC^{m-l-1}(\R)$, $k=0,1,\ldots,l$,
	are defined in terms of the
	given functions $\rho_{k,l} \in BC^{m-l}(\R)$, $k=0,1,\ldots,l-1$, by the formulas
	\begin{eqnarray*}
		\rho_{0,l+1}(t)&:=&\rho'_{0,l}(t),\\
		\rho_{k,l+1}(t)&:=&
		\rho'_{k,l}(t)+\rho_{k-1,l}(t)\tau'(t),
		\quad k=1,\ldots,l-1,\\
		\rho_{l,l+1}(t)&:=&
		\rho_{l-1,l}(t)\tau'(t)
		+\sigma'(t)\tau'(t)^l
		+l\sigma(t)\tau'(t)^{l-1}\tau''(t).
	\end{eqnarray*}
\end{proof}

\begin{lemma}
	\label{abstract1}
	Let $\rho_1,\rho_2 \in BC^1(\R)$ and $\sigma_1,\sigma_2 \in C^{2}(\R)$ be such that
	$\sigma_1',\sigma_2' \in BC^{1}(\R)$ and
	\beq
	\label{tauinf}
	\inf_{s \in \R}|\sigma_j'(s)|>0 \quad\mbox{ for } j=1,2.
	\ee
	Then the following implication holds:
	If at least one of the following four conditions
	\begin{eqnarray}
		\label{res1}
		&&\sup_{t \in \R}|\rho_1(t) \rho_2(\sigma_1(t))\sigma'_1(t) \sigma'_2(\sigma_1(t))|<1,\\
		\label{res2}
		&&\inf_{t \in \R}|\rho_1(t) \rho_2(\sigma_1(t)) \sigma'_1(t)\sigma'_2(\sigma_1(t))|>1,\\
		\label{res3}
		&&\sup_{t \in \R}|\rho_1(\sigma_2(t)) \rho_2(t) \sigma'_1(\sigma_2(t))\sigma'_2(t)|<1,\\
		\label{res4}
		&&\inf_{t \in \R}|\rho_1(\sigma_2(t)) \rho_2(t) \sigma'_1(\sigma_2(t))\sigma'_2(t)|>1
	\end{eqnarray}
	is satisfied,
	then for all $h_1,h_2 \in BC^1(\R)$ and $w_1,w_2 \in BC(\R)$ with
	\beq
	\label{weq2}
	\left.
	\begin{array}{l}
		w_1(t)+\rho_1(t)w_2(\sigma_1(t))=h_1(t),\\ 
		w_2(t)+\rho_2(t)w_1(\sigma_2(t))=h_2(t)
	\end{array}
	\right\}
	\mbox{ for all } t \in \R,
	\ee
	the functions $w_1$ and $w_2$ belong to $BC^1(\R)$.
\end{lemma} 
\begin{proof}
	Take  $h_1,h_2 \in BC^1(\R)$ and $w_1,w_2 \in BC(\R)$ with
	\reff{weq2}. In order to show  that $w_1\in BC^1(\R)$
	and $w_2\in BC^1(\R)$, 
	it sufficies to show that $w_1\in BC^1(\R)$
	or $w_2\in BC^1(\R)$.
	
	We are going to show that  $w_1\in BC^1(\R)$ if \reff{res1} or \reff{res2}
	is satisfied. Similarly one shows that $w_2\in BC^1(\R)$ if \reff{res3} or \reff{res4}
	is satisfied.
	
	First suppose that \reff{res1} is satisfied, i.e.
	\beq
	\label{rhoest}
	\sup_{t \in \R} |\rho(t)\sigma'(t)|<1.
	\ee
	By \reff{weq2}, we have 
	$w_1(t)-\rho_1(t)\rho_2(\sigma_1(t))w_1(\sigma_2(\sigma_1(t)))=h_1(t)
	-\rho_1(t)h_2(\sigma_1(t))$
	for all $t \in \R$.
	Using the notation
	$$
	\rho(t):=\rho_1(t)\rho_2(\sigma_1(t)),\quad \sigma(t):=\sigma_2(\sigma_1(t)),\quad
	h(t):=h_1(t)
	-\rho_1(t)h_2(\sigma_1(t)),
	$$
	we rewrite \reff{rhoest} in the  form
	\beq
	\label{weq1}
	w_1(t)-\rho(t)w_1(\sigma(t))=h(t)
	\quad\mbox{ for all } t \in \R.
	\ee

	Let $BC(\R)$ denote the Banach space of all bounded
	continuous functions $w:\R\to\R$, equipped with the
	supremum norm
	$\|w\|_\infty:=\sup_{t\in\R}|w(t)|$.
	Consider the bounded linear operator
	$A\in{\cal L}(BC(\R))$ defined by
	\beq
	\label{Adef}
	[Aw](t):=\rho(t)\sigma'(t)w(\sigma(t)).
	\ee
	Due to \reff{rhoest}, the operator norm of $A$ induced
	by $\|\cdot\|_\infty$ satisfies
	$
	\|A\|=\sup_{\|w\|_\infty\le 1}\|Aw\|_\infty<1.
	$
	Consequently, the operator $I-A$ is invertible
	on $BC(\R)$. Hence, the functional equation 
	\beq
	\label{weq20}
	w_0(t)-\rho(t)\sigma'(t)w_0(\sigma(t))
	=h'(t)+\rho'(t)w_1(\sigma(t))
	\ee
	has a unique solution $w_0\in BC(\R)$.
	
	Note that \reff{weq20} is precisely the differentiated
	version of \reff{weq1}. In particular, if
	$w_1\in BC^1(\R)$, then $w_0=w_1'$. Indeed, we will show that
	\beq
	\label{lim}
	\lim_{s \to t} \frac{w_1(s)-w_1(t)}{s-t}=w_0(t) 
	\quad\mbox{ for all } t\in \R.
	\ee
	Take $s,t \in \R$ with $s \not=t$. Assumption \reff{tauinf} implies that $\sigma(s)\not=\sigma(t)$. Hence, by \reff{weq1} and \reff{weq20}, we obtain
	\begin{eqnarray*}
		&&\frac{w_1(s)-w_1(t)}{s-t}-w_0(t)=\frac{\rho(s)w_1(\sigma(s))+h(s)
			-\rho(t)w_1(\sigma(t))-h(t)}{s-t}\\
		&&\qquad-\rho(t)\sigma'(t)w_0(\sigma(t))
		-\rho'(t)w_1(\sigma(t))-h'(t)=\left(\frac{\rho(s)-\rho(t)}{s-t}
		-\rho'(t)\right)w_1(\sigma(t))\\
		&&\qquad+\frac{\rho(s)-\rho(t)}{s-t}
		\Big(w_1(\sigma(s))-w_1(\sigma(t))\Big)+\frac{h(s)-h(t)}{s-t}-h'(t)\\
		&&\qquad+\rho(t)\frac{\sigma(s)-\sigma(t)}{s-t}
		\left(
		\frac{w_1(\sigma(s))-w_1(\sigma(t))}
		{\sigma(s)-\sigma(t)}
		-w_0(\sigma(t))
		\right)\\
		&&\qquad+\rho(t)
		\left(\frac{\sigma(s)-\sigma(t)}{s-t}
		-\sigma'(t)\right)w_0(\sigma(t)).
	\end{eqnarray*}
	Moreover,
	\begin{eqnarray*}
		&&\lim_{s \to t}\left(\frac{\rho(s)-\rho(t)}{s-t}-\rho'(t)\right)w_1(\sigma(t))=0,\\
		&&\lim_{s\to t}\frac{\rho(s)-\rho(t)}{s-t}\Big(w_1(\sigma(s))-w_1(\sigma(t))\Big)=0,\\
		&&\lim_{s \to t}\frac{h(s)-h(t)}{s-t}-h'(t)=0,\\
		&&\lim_{s \to t}\rho(t)\left(\frac{\sigma(s)-\sigma(t)}{s-t}-\sigma'(t)\right)w_0(\sigma(t))=0
	\end{eqnarray*}
	for every $t \in \R$.
	Moreover, because of assumption \reff{rhoest}, there exist 
	$\delta>0$ and $c \in (0,1)$ such that 
	$$
	\left|\rho(t)\frac{\sigma(s)-\sigma(t)}{s-t}\right|
	\le c<1 \mbox{ for } |s-t|\le\delta.
	$$ 
	It follows that
	$$
	\limsup_{s \to t}\left|\frac{w_1(s)-w_1(t)}{s-t}-w_0(t)\right|
	\le c \limsup_{s \to t}\left|\frac{w_1(\sigma(s))-w_1(\sigma(t))}{\sigma(s)-\sigma(t)}-w_0(\sigma(t))
	\right|
	$$
	and, therefore,
	$$
	\sup_{t \in \R}\limsup_{s \to t}\left|\frac{w_1(s)-w_1(t)}{s-t}-w_0(t)\right|=0,
	$$
	i.e. \reff{lim} is proved.

	Now, let us consider the case \reff{res2}, i.e. $\inf_{t \in \R} |\rho(t)\sigma'(t)|>1$.
	By assumption~\reff{tauinf}, the function  $\sigma$ is a bijection from $\R$ onto $\R$.
	Consequently, \reff{weq1} is equivalent to
	$$
	\frac{w_1(\sigma^{-1}(t))}{\rho(\sigma^{-1}(t))}-w_1(t)=\frac{h(\sigma^{-1}(t))}{\rho(\sigma^{-1}(t)}
	\quad\mbox{ for all } t \in \R.
	$$ 
	We proceed as above by replacing $\sigma(t)$ by $\tilde{\sigma}(t):=\sigma^{-1}(t)$, $\rho(t)$ by $\tilde{\rho}(t):=1/\rho(\sigma^{-1}(t))$, and $h(t)$ by $\tilde{h}(t):=h(\sigma^{-1}(t))/\rho(\sigma^{-1}(t))$. 
	Then \reff{res2} implies that
	$$
	|\tilde{\rho}(t)\tilde{\sigma}'(t)|=\frac{1}{|\rho(\sigma^{-1}(t))\sigma'(\sigma^{-1}(t))|}\le \frac{1}{\inf_{s \in \R} |\rho(s)\sigma'(s)|}<1.
	$$
	Hence, similarly to the above, we obtain that $w_1 \in BC^1(\R)$.
\end{proof}

\begin{rem}\rm
	\label{locun}
	Lemma \ref{abstract1} provides sufficient conditions under which every  solution $(u_1,u_2) \in BC(\R)^2$ to system \reff{weq2}
	belongs to $BC^1(\R)^2$, provided that  $h_1,h_2\in BC^1(\R)$.
	
	A simpler question is to find similar sufficient conditions for the existence and uniqueness of a solution $(u_1,u_2) \in BC(\R)^2$ to system \reff{weq2}
	for arbitrary  right-hand sides $h_1,h_2\in BC(\R)$. For example, each of the following conditions is sufficient:
	$
	\sup_{t \in \R}|\rho_1(t) \rho_2(\sigma_1(t))|<1,
	$
	or 
	$
	\inf_{t \in \R}|\rho_1(t) \rho_2(\sigma_1(t))|>1,
	$
	or 
	$
	\sup_{t \in \R}|\rho_1(\sigma_2(t)) \rho_2(t)|<1,
	$
	or 
	$
	\inf_{t \in \R}|\rho_1(\sigma_2(t)) \rho_2(t)|>1$.
\end{rem}

\begin{rem}\rm
	Let us consider  what may happen if none of the conditions  \reff{res1}--\reff{res4} of Lemma~\ref{abstract1} is satisfied.
	
	If $\rho_1(t)=\rho_2(t)=-1$, $\sigma_1(t)=\sigma_2(t)=t+1$, and $h_1(t)=h_2(t)=0$ for all $t \in \R$, 
	then the conclusion of Lemma \ref{abstract1} fails. Indeed, in this case any 1-periodic functions
	$w_1,w_2\in BC(\R)$  satisfy system \reff{weq2}, including continuous 1-periodic functions that do not belong to $C^1(\R)$. 
	
	If $\rho_1(t)=\rho_2(t)=-1$, $\sigma_1(t)=\sigma_2(t)=t+1$ and $h_1(t)=h_2(t)=1$ for all $t \in \R$, 
	then
	there do not exist bounded continuous solutions to the system $w_1(t)-w_2(t+1)=w_2(t)-w_1(t+1)=1$. 
	
	Now, suppose that $\rho_1(t)=\rho_2(t)=-1/2$, $\sigma_1(t)=\sigma_2(t)=2t$, and $h_1(t)=h_2(t)=\sin t$ for all $t \in \R$. 
	Using a linear operator analogous to the one
	defined in \reff{Adef}, one can easily show
	that the system
	$$
	w_1(t)-\frac{1}{2} w_2(2t)=w_2(t)- \frac{1}{2}w_1(2t)=\sin t.
	$$
	has a unique bounded
	continuous solution. However, if $w_1$ and $w_2$ were continuously
	differentiable, then we would have
	$w_1'(t)-w_2'(2t)=w_2'(t)-w_1'(2t)=\cos t$.  Setting $t=0$ yields a contradiction.
	Thus, the conclusion of Lemma~\ref{abstract1}
	fails in this case as well.

	In other words, even if all the assumptions of
	Lemma~\ref{abstract1} except for the nonresonance
	conditions \reff{res1}--\reff{res4} are satisfied,
	each of the following situations may occur:
	system \reff{weq2} has no bounded continuous solutions, or
	it has a unique bounded continuous solution which
	is not $C^1$-smooth, or it has infinitely many
	bounded continuous solutions, including some that
	are not $C^1$-smooth.
	
\end{rem}


\end{document}